\documentclass[10pt]{amsart}
\usepackage{amssymb,amsmath,booktabs,url}
\usepackage[hmargin=0.95in,vmargin=0.75in]{geometry}
\usepackage{microtype}
\usepackage{enumitem}
\setlist{itemsep=0pt,topsep=2pt}

\newtheorem{theorem}{Theorem}[section]
\newtheorem{lemma}[theorem]{Lemma}

\newtheorem{corollary}[theorem]{Corollary}
\newtheorem{question}[theorem]{Question}
\theoremstyle{definition}
\newtheorem{definition}[theorem]{Definition}
\newtheorem{problem}[theorem]{Problem}
\theoremstyle{remark}

\makeatletter
\def\section{\@startsection{section}{1}\z@{.5\linespacing\@plus.5\linespacing}{.3\linespacing}{\normalfont\scshape\centering}}
\makeatother
\newcommand{\F}{\mathbb{F}}
\newcommand{\R}{R^t_{t-1}}
\newcommand{\Adm}{\mathrm{Adm}}
\newcommand{\ob}{\bar\omega}

\title[Colour-avoiding double stars]{On $(t-1)$-chromatic Ramsey number of double stars}

\author{Amir Khamseh}
\address{Department of Mathematics, Kharazmi University, Tehran, Iran}
\email{khamseh@khu.ac.ir, amirkhamseh114@gmail.com}

\author{Mohammad Hassan Safareh}
\address{Department of Mathematics, Kharazmi University, Tehran, Iran}
\email{mh.safareh@khu.ac.ir}


\begin{document}
\begin{abstract}
For a graph $G$ and $t\ge 2$, the $(t-1)$-chromatic Ramsey number $\R(G)$ is the least $n$ such that every
$t$-colouring of the edges of $K_n$ contains a copy of $G$ missing at least one colour. For the double star
$D(a,b)$ (an edge $uv$ with $a$ pendant edges at $u$ and $b$ at $v$) there are two trivial lower bounds, the
number of vertices $a+b+2$ and the value for the star $K_{1,b+1}$, and one may ask whether $\R(D(a,b))$ always
equals the larger of the two. We show that it does for $a=1$ and every $t\ge 3$. For $t=3$ it does not for
$D(a,a)$ when $a\in\{10,15\}$ or $a\ge 28$: then $R^3_2(D(a,a))\ge 2a+3$, while the larger trivial bound is
$2a+2$. The colourings are built from polarity graphs of projective planes, with $2a-56$ added vertices for
$a\ge 28$. 
\end{abstract}
\maketitle

\section{Introduction}

All graphs are finite and simple. A \emph{$t$-colouring} of a graph maps its edges to $[t]=\{1,\dots,t\}$
(not all colours need be used). Given a $t$-colouring of $K_n$, a subgraph is \emph{colour-avoiding} if some
colour is absent from it.

\begin{definition}
For a graph $G$ and $t\ge 2$, the \emph{$(t-1)$-chromatic Ramsey number} $\R(G)$ is the least $n$ such that every
$t$-colouring of $K_n$ contains a colour-avoiding copy of $G$.
\end{definition}

This generalisation was introduced by Erd\H{o}s, Hajnal and Rado \cite{EHR}. 
For $t=2$ this is the classical diagonal Ramsey number $R(G,G)$. The parameter is the case $s=t-1$ of the
$s$-chromatic (or $d$-chromatic) Ramsey numbers of Chung, Chung and Liu~\cite{CCL,CL}; it also appears as the
weakened Ramsey number of Harborth and M\"oller~\cite{HM}; see Budden's monograph~\cite{Bu} and his complementary treatment of star-critical
Ramsey numbers~\cite{BuddenStar}, as well as the work of Budden, Moun and Jakhar
on star-critical weakened Ramsey numbers~\cite{BMJ}. A $t$-colouring of $K_n$ is \emph{bad} for $G$ if it has no colour-avoiding
copy of $G$. Deleting a vertex keeps a colouring bad, so
\[
\R(G)=1+\max\{n:\ K_n \text{ has a bad $t$-colouring for } G\}.
\]

The value is known exactly for stars: Chung, Chung and Liu~\cite{CCL} treated $t=3$, and Khamseh and
Omidi~\cite{KO} determined it for all $t$ and, under a mild condition, the off-diagonal multi-star version; Yi
and Luo~\cite{YL} determined all $s$-chromatic Ramsey numbers of stars. Exact results are also known for linear
forests~\cite{KO2,Khamseh2020,Khamseh2025}, and Gy\'arf\'as, S\'ark\"ozy and Selkow~\cite{GSS} determined, for $s=t-1$, how many vertices
can be covered by $s$ monochromatic matchings in every $t$-colouring of $K_n$. 
For similar results see ~\cite{ABCK, BB, BSZ, Kh18}. 
For paths, Bucić and
Khamseh~\cite{BK} proved $\R(P_\ell)=\ell+\lfloor(\ell-2)/(2^t-2)\rfloor$, and they remark that general trees
might also be interesting~\cite[\S4]{BK}.

The simplest trees with two vertices of large degree are the double stars. For $1\le a\le b$, the
\emph{double star} $D(a,b)$ is the tree consisting of an edge $uv$ together with $a$ pendant edges at $u$ and $b$
pendant edges at $v$; it has $a+b+2$ vertices. We call $u$ the \emph{small centre} and $v$ the \emph{large
centre}. Two lower bounds are immediate: $\R(D(a,b))\ge a+b+2$, since $K_{a+b+1}$ contains no copy of $D(a,b)$
at all; and $\R(D(a,b))\ge \R(K_{1,b+1})$, since every colour-avoiding copy of $D(a,b)$ contains a
colour-avoiding copy of $K_{1,b+1}$. 
For $t=2$ the parameter is the ordinary Ramsey number of the double star, which has been studied since Grossman,
Harary and Klawe~\cite{GHK} disproved Burr's suspicion~\cite{BuIn} that trees are governed by their canonical
colourings; see Norin, Sun and Zhao~\cite{NSZ}, Flores Dub\'o and Stein~\cite{FDS}, and, for trees of small maximum degree,
Haxell, {\L}uczak and Tingley~\cite{HLT}. The corresponding star values are due to Harary~\cite{Har} for two colours and
to Burr and Roberts~\cite{BRo} for monochromatic copies in $t$ colours; the latter question has recently been
studied for double stars by Ruotolo and Song~\cite{RS} and, for balanced double stars, by Bal, DeBiasio and
Oren-Dahan~\cite{BDO}. These results concern monochromatic copies and do not bear directly on colour-avoiding
copies for $t\ge3$. For background on small Ramsey numbers we refer to Radziszowski's survey~\cite{Ra}.

For general trees the above trivial bounds (the number of vertices and the value for the largest star) are already
known not to determine $\R$: a path $P_\ell$ contains no star larger than $K_{1,2}$, and $\R(K_{1,2})\le3$ for $t\ge3$ by
Lemma~\ref{lem:star}, so the formula of Bucić and Khamseh exceeds both bounds as soon as $\ell\ge 2^t$. There the
excess appears only for long paths. Double stars are at the other extreme: they have diameter three and two
centres of large degree. For them we ask the following.

\begin{question}\label{q:D}
Is it true that for all $t\ge 3$ and $1\le a\le b$,
\[
\R(D(a,b))=\max\{\R(K_{1,b+1}),\ a+b+2\}\,?
\]
\end{question}

The answer is yes when $a=1$, for every $t\ge 3$ (Theorem~\ref{thm:a1}), but for $t=3$ it is no for all but
finitely many balanced double stars.

\begin{theorem}\label{thm:main}
Let $a\in\{10,15\}$ or $a\ge 28$. Then
\[
R^3_2(D(a,a))\ \ge\ 2a+3\ >\ \max\{R^3_2(K_{1,a+1}),\ 2a+2\}.
\]
\end{theorem}

\begin{proof}
The right-hand inequality holds for every $a\ge 1$: Lemma~\ref{lem:star} with $t=3$ and $k=a+1$ gives
$R^3_2(K_{1,a+1})\le a+2+\lfloor a/2\rfloor\le 2a+2$. The left-hand inequality is Theorem~\ref{thm:q4} for $a=10$,
Theorem~\ref{thm:q5} for $a=15$, and Theorem~\ref{thm:all} for $a\ge 28$.
\end{proof}

With Corollary~\ref{cor:upper}, $2a+3\le R^3_2(D(a,a))\le 3a+2$ for these $a$. The excess over the trivial
bounds is $+1$, and it has a different source from the excess for paths. A colour-avoiding double
star needs two centres with few common neighbours in the avoided colour, and we build colourings whose sparse
colour classes have diameter two. Polarity graphs~\cite{ER,Pa} are diameter-two graphs of very small degree. For
$a=q(q+1)/2$, $q$ a prime power, we colour the points of $PG(2,q)$ and one further vertex; we do this for $q=4$
(Section~\ref{sec:q4}) and $q=5$ (Section~\ref{sec:q5}). For every $a\ge 28$ we add $2a-56$ vertices to the plane
of order $7$ (Section~\ref{sec:all}). Sections~\ref{sec:prelim}--\ref{sec:polarity} contain the tools, the case $a=1$
and the upper bound.

\section{An embedding criterion}\label{sec:prelim}

Fix a $t$-colouring $\chi$ of $K_n$. For a vertex $x$ and a colour $c$ let $N_c(x)$ be the set of vertices joined
to $x$ by an edge of colour $c$, and $d_c(x)=|N_c(x)|$. Thus $\sum_{c=1}^t d_c(x)=n-1$ for every $x$.

\begin{lemma}\label{lem:star}
A colour-avoiding copy of $K_{1,k}$ with centre $x$ and missing colour $c$ exists if and only if
$d_c(x)\le n-1-k$. Consequently every bad $t$-colouring of $K_n$ for $K_{1,k}$ satisfies
$(t-1)(n-1)\le t(k-1)$, and $\R(K_{1,k})\le k+1+\lfloor (k-1)/(t-1)\rfloor$.
\end{lemma}

\begin{proof}
The first statement is clear: we need $k$ edges at $x$ whose colour is not $c$. In a bad colouring this fails for
every $x$ and $c$, so $d_c(x)\ge n-k$ for all $c$; summing over the $t$ colours gives $n-1\ge t(n-k)$, which is
the stated inequality. It gives $n\le k+\lfloor (k-1)/(t-1)\rfloor$ for bad colourings, hence the bound.
\end{proof}

\begin{lemma}[]\label{lem:criterion}
Let $1\le a\le b$, $n\ge a+b+2$ and $e=n-a-b-2$. A $t$-colouring of $K_n$ contains a copy of $D(a,b)$ missing
colour $c$ if and only if there are distinct vertices $x,y$ with
(C1)~$\chi(xy)\ne c$; (C2)~$d_c(x)\le b+e$; (C3)~$d_c(y)\le a+e$; and (C4)~$|N_c(x)\cap N_c(y)|\le e$. Here $x$ is the small and $y$ the large centre.
\end{lemma}

\begin{proof}
Suppose such $x,y$ exist. Let $A$ be the set of vertices $z\notin\{x,y\}$ with $\chi(xz)\ne c$, and $B$ the
analogous set for $y$. Then $|A|=n-2-d_c(x)+[\chi(xy)=c]=n-2-d_c(x)\ge a$ by (C1) and (C2), and similarly
$|B|\ge b$. A vertex $z\notin\{x,y\}$ lies outside $A\cup B$ exactly when $z\in N_c(x)\cap N_c(y)$, so
$|A\cup B|=n-2-|N_c(x)\cap N_c(y)|\ge a+b$ by (C4). Put $A'=A\setminus B$, $B'=B\setminus A$ and $C=A\cap B$.
Take as many leaves of $x$ as possible from $A'$ and of $y$ from $B'$, and fill the deficits from $C$. This is
possible: if only $x$ has a deficit it is $a-|A'|\le |C|$ because $|A'|+|C|=|A|\ge a$; the case of $y$ is the
same; and if both have deficits, their sum is $a+b-|A'|-|B'|\le |C|$ because $|A'|+|B'|+|C|=|A\cup B|\ge a+b$.
All edges of the resulting copy of $D(a,b)$ avoid colour $c$.

Conversely, in a copy of $D(a,b)$ with small centre $x$ and large centre $y$ that misses $c$, the vertex $x$ has
$a+1$ edges of colour different from $c$, so $d_c(x)\le n-1-(a+1)=b+e$. Similarly $d_c(y)\le a+e$, and
$\chi(xy)\ne c$. The $a+b$ leaves are not in $N_c(x)\cap N_c(y)$, so $|N_c(x)\cap N_c(y)|\le n-2-(a+b)=e$.
\end{proof}

\begin{lemma}[Merging colours]\label{lem:merge}
For every graph $G$ and $t\ge 3$, $\R(G)\le R^{t-1}_{t-2}(G)$. Hence $\R(G)\le R(G,G)$.
\end{lemma}

\begin{proof}
Given a $t$-colouring of $K_n$ with $n\ge R^{t-1}_{t-2}(G)$, identify the colours $t-1$ and $t$. The resulting
$(t-1)$-colouring has a copy of $G$ missing some colour, and this copy misses the same colour (or both $t-1$ and
$t$) in the original colouring. Iterating gives the second statement.
\end{proof}

\section{The case $a=1$ and an upper bound}\label{sec:bounds}

\begin{theorem}\label{thm:a1}
For $t\ge 3$ and $b\ge 1$, $\R(D(1,b))=\max\{\R(K_{1,b+1}),\ b+3\}$.
\end{theorem}

\begin{proof}
The lower bound was explained in the introduction. For the upper bound fix a $t$-colouring of $K_n$,
where $n\ge\max\{\R(K_{1,b+1}),\,b+3\}$. Since $n\ge \R(K_{1,b+1})$, there are a vertex $v$ and a colour $i$ such that the
set $W=\{w: \chi(vw)\ne i\}$ has $|W|\ge b+1$. We find a copy of $D(1,b)$ that
misses some colour.

\emph{Case $|W|\ge b+2$.} Suppose first that some $w\in W$ and $u\notin\{v,w\}$ have $\chi(wu)\ne i$. Take $v$ as the large
centre with $b$ leaves in $W\setminus\{w,u\}$ (there are at least $b$ such vertices), and $w$ as the small centre
with leaf $u$. This copy misses $i$. Otherwise every $w\in W$ is joined to every vertex other than $v$ in colour
$i$. Choose distinct $w,x\in W$ and a colour $j\notin\{i,\chi(xv)\}$, which exists since $t\ge 3$. Take $w$ as
the large centre and $x$ as the small centre with leaf $v$; the edge $wx$ has colour $i\ne j$ and $xv$ has
colour $\chi(xv)\ne j$. The leaves of $w$ are $b$ of the $n-3\ge b$ vertices outside $\{w,x,v\}$, all joined to
$w$ in colour $i$. This copy misses $j$.

\emph{Case $|W|=b+1$.} Then $U=V\setminus(W\cup\{v\})$ is non-empty because $n\ge b+3$. If some $w\in W$ and
$u\in U$ have $\chi(wu)\ne i$, then $v$ with leaves $W\setminus\{w\}$, together with $w$ as the small centre with
leaf $u$, is a copy missing $i$. Otherwise all $W$--$U$ edges have colour $i$. Choose $u\in U$, $w\in W$ and
$j\notin\{i,\chi(wv)\}$. Then $u$ as the large centre with leaves $W\setminus\{w\}$ (all edges of colour $i$),
the edge $uw$ (colour $i$), and $w$ as the small centre with leaf $v$ form a copy missing $j$.
\end{proof}

\begin{corollary}\label{cor:upper}
For $t\ge 3$ and $a\ge 1$, $\R(D(a,a))\le 3a+2$.
\end{corollary}

\begin{proof}
We note that this follows from known results. By Lemma~\ref{lem:merge}, $\R(D(a,a))\le R(D(a,a),D(a,a))$. Let
$S(p,r)$, $p\ge r\ge 1$, be the double star with $p$ and $r$ leaves at its two centres. Grossman, Harary and
Klawe~\cite{GHK} proved (see also~\cite[Theorem~1.1]{NSZ}) that $R(S(p,r),S(p,r))=\max\{2p+1,\,p+2r+2\}$ if $p$
is odd and $r\le 2$, and that $R(S(p,r),S(p,r))=\max\{2p+2,\,p+2r+2\}$ if $p$ is even or $r\ge 3$, provided in
this second case that $p\le\sqrt2\,r$ or $p\ge 3r$. With $p=r=a$ we are in the first case if $a=1$ and in the
second otherwise, and both give $3a+2$.
(Similarly, $\R(D(a,b))\le\max\{2b+2,\,b+2a+2\}$ whenever $b$ is odd and $a\le2$, or $b\le\sqrt2\,a$, or
$b\ge 3a$.)
\end{proof}

\section{A sufficient condition for bad colourings}\label{sec:frame}

From now on $t=3$. In our colourings one vertex $v$ has no edge of colour $3$, every other vertex has almost all
its edges in colour $3$, and colours $1,2$ are handled by diameter-two conditions.

\begin{theorem}\label{thm:frame}
Let $1\le a\le b$, and let $W$ be a set of $a+b+1$ vertices partitioned as $W=X_1\sqcup X_2$ with
$|X_1|\ge b+1$. Let $H_1,H_2$ be edge-disjoint graphs on $W$ such that
\begin{enumerate}
\item[(i)] $\deg_{H_1}(w)+\deg_{H_2}(w)\le a-1$ for every $w\in W$;
\item[(ii)] any two distinct vertices of $W$ that are not both in $X_2$ are adjacent in $H_2$ or have a common
neighbour in $H_2$;
\item[(iii)] every $x\in X_1$ has an $H_2$-neighbour in $X_2$;
\item[(iv)] any two distinct vertices of $W$ that are not both in $X_1$ are adjacent in $H_1$ or have a common
neighbour in $H_1$.
\end{enumerate}
Add a vertex $v$ and colour $K_{a+b+2}$ on $W\cup\{v\}$ as follows: $vx$ gets colour $i$ for $x\in X_i$
($i=1,2$); edges of $H_i$ get colour $i$; all other edges inside $W$ get colour $3$. This colouring is bad for
$D(a,b)$. Hence $R^3_2(D(a,b))\ge a+b+3$.
\end{theorem}

\begin{proof}
We apply Lemma~\ref{lem:criterion} with $e=0$ and show that for no colour $c$ is there a pair $x,y$ satisfying
(C1)--(C4). Every $w\in W$ has $a+b$ edges inside $W$, at most $a-1$ of which have colour $1$ or $2$ by (i), so
$d_3(w)\ge b+1$ for all $w\in W$.

\emph{Colour $3$.} By (C3) the large centre $y$ satisfies $d_3(y)\le a\le b$, so $y=v$. By (C2)
the small centre $x$ satisfies $d_3(x)\le b$, so $x=v$ too, a contradiction.

\emph{Colour $1$.} We have $d_1(v)=|X_1|\ge b+1>b\ge a$, so $v$ violates both (C2) and (C3); thus $x,y\in W$ and
$xy\notin E(H_1)$ by (C1). If $x,y\in X_1$, then $v$ is a common neighbour of colour $1$. Otherwise (iv) gives a
common $H_1$-neighbour. So (C4) fails.

\emph{Colour $2$.} If $v$ is one of the centres, the other centre $z\in W$ satisfies $\chi(vz)\ne 2$ by (C1), so
$z\in X_1$. Now $N_2(v)=X_2$, and by (iii) $z$ has a neighbour of colour $2$ in $X_2$, so (C4) fails. If
$x,y\in W$, then $xy\notin E(H_2)$; if both lie in $X_2$ then $v$ is a common neighbour of colour $2$, and
otherwise (ii) gives a common $H_2$-neighbour. Again (C4) fails.
\end{proof}

\section{Polarity graphs}\label{sec:polarity}

Let $q$ be a prime power and $\F_q$ the field with $q$ elements. The points of the projective plane $PG(2,q)$
are the one-dimensional subspaces of $\F_q^3$; let $P$ be the set of the $q^2+q+1$ points. For points $x,y$ the
condition $x\cdot y=x_1y_1+x_2y_2+x_3y_3=0$ does not depend on the chosen representatives, and
$x^\perp=\{z\in P: z\cdot x=0\}$ is a line. Since the form is nondegenerate, $x\mapsto x^\perp$ is a bijection from
points to lines, and $z\in x^\perp$ if and only if $x\in z^\perp$. The \emph{polarity graph} $ER_q$ has vertex set
$P$, and distinct points $x,y$ are adjacent when $x\cdot y=0$. Call $x$ \emph{absolute} if $x\cdot x=0$.

\begin{lemma}[\cite{Br,ER,ERS}]\label{lem:ER}
\begin{enumerate}
\item[(a)] $N_{ER_q}(x)=x^\perp\setminus\{x\}$; absolute points have degree $q$ and other points degree $q+1$.
\item[(b)] For any two distinct points $x,y$ there is exactly one point $z$ with $z\cdot x=z\cdot y=0$. Hence
two non-adjacent points have exactly one common neighbour, and $ER_q$ has diameter $2$.
\end{enumerate}
\end{lemma}

\begin{proof}
(a) A line has $q+1$ points. (b) The two equations are independent. If $x\not\sim y$, then $z\ne x,y$, so $z$
is a common neighbour, and any common neighbour is a solution.
\end{proof}

\emph{The polarity frame.} Let $a=b=q(q+1)/2$, so that $|P|=2a+1$. Fix a non-absolute point $u_0$, put
$H_2=ER_q$, $X_2=N_{H_2}(u_0)=u_0^\perp$ (the \emph{poles}) and $X_1=P\setminus X_2$. Then (ii) of
Theorem~\ref{thm:frame} holds for all pairs by Lemma~\ref{lem:ER}(b), and $|X_1|=q^2\ge b+1$ for $q\ge 2$. For
(iii), $u_0$ is adjacent to all poles, and every other $x\in X_1$ is not adjacent to $u_0$ and so has a common
neighbour with $u_0$, which is a pole. So only $H_1$ remains to be found: a graph on $P$, edge-disjoint from $ER_q$,
satisfying (iv) and the degree bounds below. We say that $w$ \emph{reaches} $z$ if $wz\in E(H_1)$ or $w$ and $z$
have a common $H_1$-neighbour; as $X_1=P\setminus X_2$, (iv) says that every pole reaches every other point. By
Lemma~\ref{lem:ER}(a), (i) becomes
\begin{equation}\label{eq:budget}
\deg_{H_1}(x)\le a-2-q \text{ if $x$ is not absolute},\qquad \deg_{H_1}(x)\le a-1-q \text{ if $x$ is absolute}.
\end{equation}

In Sections~\ref{sec:q5} and~\ref{sec:all} we take $u_0=(0:0:1)$, which is not absolute as $u_0\cdot u_0=1$, and
use affine coordinates: $p=(x,y)$ stands for the point $(x:y:1)$, and for a nonzero $d\in\F_q^2$ we write
$\infty_d$ for the pole $(d_1:d_2:0)$. Let $O=(0,0)=u_0$ and $p\circ p'=p_1p'_1+p_2p'_2$.
Then
\begin{equation}\label{eq:affER}
p\sim p' \iff p\circ p'=-1,\qquad \infty_d\sim p\iff d\circ p=0,\qquad \infty_d\sim\infty_{d'}\iff d\circ d'=0 .
\end{equation}
Let $Q=P\setminus(X_2\cup\{u_0\})$, the $q^2-1$ affine points other than $O$.

\begin{lemma}\label{lem:classes}
\begin{enumerate}
\item[(a)] Every $s\in Q$ is adjacent in $ER_q$ to exactly one pole, denoted $\pi(s)$. The classes
$C_w=\pi^{-1}(w)$ $(w\in X_2)$ have $q-1$ elements each, and $C_w\cup\{u_0\}\subseteq w^\perp$.
\item[(b)] A line not through $u_0$ contains at most one point of each class and at most $q$ points of $Q$.
\item[(c)] For $y\in Q$ we have $|N_{ER_q}(y)\cap Q|\le q$.
\end{enumerate}
\end{lemma}

\begin{proof}
(a) The lines through $u_0$ are the lines $w^\perp$ with $u_0\in w^\perp$, that is, with $w\in X_2$. A point $s\in Q$
lies on exactly one of them, so $s\cdot w=0$ for exactly one pole $w$, and $s\ne w$. The line $w^\perp$ contains $u_0$
and meets the line $X_2=u_0^\perp\ne w^\perp$ in one point, so $|C_w|=(q+1)-2$. (b) A line $\ell\not\ni u_0$ differs
from each $w^\perp$ and so meets it in one point. Also $\ell\cap Q=\emptyset$ if $\ell=X_2$, and otherwise $\ell$
contains a pole. (c) $N_{ER_q}(y)\subseteq y^\perp$, and $u_0\notin y^\perp$ because $y\notin u_0^\perp$; apply (b).
\end{proof}

\begin{lemma}[Relays]\label{lem:relay}
Let $W\supseteq P$ and let $H_2$ be a graph on $W$ whose edges inside $P$ are those of $ER_q$. Let
$X_2=u_0^\perp$ and $X_1=W\setminus X_2$. Let $S\subseteq Q$ meet at least three classes, and let
$H_1=E_1\cup E_2$, where $E_1=\{ws:\ w\in X_2,\ s\in S,\ \pi(s)\ne w\}$ and $E_2$ is a set of pairs $ys$ with $y\in
X_1$, $s\in S\setminus\{y\}$ and $ys\notin E(H_2)$, such that every $y\in X_1$ has two $E_2$-neighbours $s,s'$ with
$\pi(s)\ne\pi(s')$. Then $H_1,H_2$ are edge-disjoint and (iv) of Theorem~\ref{thm:frame} holds.
\end{lemma}

\begin{proof}
If $ws\in E_1$ then $\pi(s)\ne w$, so $ws\notin E(ER_q)$ by Lemma~\ref{lem:classes}(a); edges of $E_2$ are not in
$H_2$ by assumption. For (iv) let $w$ be a pole. If $w'$ is another pole, some $s\in S$ has
$\pi(s)\notin\{w,w'\}$, and $s$ is a common $E_1$-neighbour. If $y\in X_1$, one of its two $E_2$-neighbours, say
$s$, has $\pi(s)\ne w$; then $ws\in E_1$, $ys\in E_2$, and $s\notin\{w,y\}$.
\end{proof}

\section{The plane of order $4$}\label{sec:q4}

Let $\F_4=\{0,1,\omega,\ob\}$ with $\ob=\omega^2=\omega+1$; the characteristic is $2$. Let $a=b=10$, so
$|P|=21=2a+1$. Put $L(x)=x_1+x_2+x_3$. Since $x\cdot x=L(x)^2$, the absolute points form the line $A=\{L=0\}$. We
take $u_0=(1:1:1)$; then $u_0\cdot x=L(x)$, so $X_2=u_0^\perp=A$ consists of the five absolute points, and $u_0$
is not absolute. Conditions (ii), (iii) and $|X_1|\ge b+1$ hold as in Section~\ref{sec:polarity}. By
\eqref{eq:budget} we need $\deg_{H_1}\le 4$ on $X_1$ and $\deg_{H_1}\le 5$ on poles.

\begin{lemma}\label{lem:aff4}
Let $g_1=(1,1,0)$, $g_2=(0,1,1)$. For $p=(p_1,p_2)\in\F_4^2$ let $[p]$ be the point
$u_0+p_1g_1+p_2g_2=(1+p_1:1+p_1+p_2:1+p_2)$, and for $d\ne0$ let $P[d]$ be the point $d_1g_1+d_2g_2$. Put
$\det(p,p')=p_1p'_2+p_2p'_1$; since the characteristic is $2$, this is the determinant of the matrix with rows
$p,p'$. Then $p\mapsto[p]$ is a bijection from $\F_4^2$ onto $X_1$ with $[0]=u_0$, the poles are the points $P[d]$,
and
\[
[p]\sim[p']\iff\det(p,p')=1,\qquad P[d]\sim[p]\iff p\in\F_4d,\qquad\text{no two poles are adjacent.}
\]
\end{lemma}

\begin{proof}
$g_1,g_2$ is a basis of $K=\{x\in\F_4^3:L(x)=0\}$, so the poles are the $P[d]$. A point $p\notin A$ has a unique
representative with $L=1$, namely $u_0+p_1g_1+p_2g_2$ for a unique $p\in\F_4^2$. The form satisfies $g_1\cdot
g_1=g_2\cdot g_2=0$, $g_1\cdot g_2=1$, $u_0\cdot u_0=1$ and $u_0\cdot g_i=L(g_i)=0$. Hence $[p]\cdot[p']=1+\det(p,p')$,
$[p]\cdot P[d]=\det(p,d)$ and $P[d]\cdot P[d']=\det(d,d')$, which is nonzero for non-proportional $d,d'$.
\end{proof}

From now on we write $p$ for $[p]$ and $O=(0,0)=u_0$. For $d\ne0$ the \emph{spoke} $l_d=\{sd:s\in\F_4^*\}$ has three
points, and the $15$ points other than $O$ are partitioned into five spokes. Let
\[
T=\{(1,0),(0,1),(1,1)\},\qquad \gamma=(1,\omega),\qquad \bar\gamma=(1,\ob),
\]
let $S=\bigcup_{\tau\in T}l_\tau$ (nine points), let $X_\gamma=\{(1,\ob),(\ob,\omega)\}\subset l_{\bar\gamma}$,
$X_{\bar\gamma}=\{(1,\omega),(\omega,\ob)\}\subset l_\gamma$, and let $Z=\{O,P[\gamma],P[\bar\gamma]\}\cup l_\gamma\cup l_{\bar\gamma}$ (nine
elements). Thus $P$ is the disjoint union of $S$, $Z$ and the three poles $P[\tau]$, $\tau\in T$. Let $\sigma$ be the
cyclic permutation $(1,0)\mapsto(0,1)\mapsto(1,1)\mapsto(1,0)$ of $T$. The graph $H_1$ has $43$ edges:
\begin{enumerate}
\item[(R1)] the three poles $P[\tau]$, $\tau\in T$, form a triangle;
\item[(R2)] $P[\tau]$ -- every point of $l_{\sigma(\tau)}$, for $\tau\in T$;
\item[(R3)] every $z\in Z$ is joined to the point $\omega^{\kappa_\tau(z)}\tau$ of $l_\tau$, for each $\tau\in T$, where the word
$\kappa(z)\in\mathbb{Z}_3^3$, with coordinates $\kappa_\tau(z)$ for $\tau=(1,0),(0,1),(1,1)$, is given in Table~\ref{tab:words};
\item[(R4)] $P[\gamma]$ -- $X_\gamma$ and $P[\bar\gamma]$ -- $X_{\bar\gamma}$.
\end{enumerate}

\begin{table}[ht]
\caption{The words $\kappa(z)$ of (R3), the resulting neighbours, and, for affine $z$, the values of $\det(z,\cdot)$
at its (R3)-neighbours on $l_{(1,0)}$, $l_{(0,1)}$, $l_{(1,1)}$, in this order.}\label{tab:words}
\small\setlength{\tabcolsep}{3pt}
\begin{tabular}{lccccccccc}
\toprule
$z$ & $O$ & $P[\gamma]$ & $P[\bar\gamma]$ & $(1,\omega)$ & $(\ob,1)$ & $(\omega,\ob)$ & $(1,\ob)$ & $(\omega,1)$ & $(\ob,\omega)$\\
$\kappa(z)$ & $000$ & $011$ & $022$ & $110$ & $121$ & $201$ & $220$ & $212$ & $102$\\
\midrule
on $l_{(1,0)}$ & $(1,0)$ & $(1,0)$ & $(1,0)$ & $(\omega,0)$ & $(\omega,0)$ & $(\ob,0)$ & $(\ob,0)$ & $(\ob,0)$ & $(\omega,0)$\\
on $l_{(0,1)}$ & $(0,1)$ & $(0,\omega)$ & $(0,\ob)$ & $(0,\omega)$ & $(0,\ob)$ & $(0,1)$ & $(0,\ob)$ & $(0,\omega)$ & $(0,1)$\\
on $l_{(1,1)}$ & $(1,1)$ & $(\omega,\omega)$ & $(\ob,\ob)$ & $(1,1)$ & $(\omega,\omega)$ & $(\omega,\omega)$ & $(1,1)$ & $(\ob,\ob)$ & $(\ob,\ob)$\\
$\det$ & -- & -- & -- & $\ob,\omega,\ob$ & $\omega,\omega,\ob$ & $\omega,\omega,\omega$ & $\omega,\ob,\omega$ & $\ob,\ob,\omega$ & $\ob,\ob,\ob$\\
\bottomrule
\end{tabular}
\end{table}

The nine words are exactly the elements of the linear code $\mathcal C=\{w\in\mathbb{Z}_3^3:w_2=w_1+w_3\}$ (with
positions $1,2,3$ corresponding to $(1,0),(0,1),(1,1)$). We use three facts about $\mathcal C$.
\begin{enumerate}
\item[(W1)] Two distinct words agree in at most one position: their difference lies in $\mathcal C$, and a word of
$\mathcal C$ with two zero coordinates is zero.
\item[(W2)] In each position each symbol occurs in exactly three words: by (W1) the words with a fixed symbol in
one position are determined by their symbol in another position, so there are at most three of them; since there
are $9$ words and $3$ symbols, there are exactly three.
\item[(W3)] Two words agree in no position iff their difference is $\pm(1,2,1)$: if $w\in\mathcal C$ has no zero
coordinate then $w_1=w_3$, since otherwise $w_2=w_1+w_3=0$. The cosets of $\langle(1,2,1)\rangle$ in $\mathcal C$
are $\{000,121,212\}$, $\{011,220,102\}=\kappa(\{P[\gamma]\}\cup X_\gamma)$ and $\{022,110,201\}=\kappa(\{P[\bar\gamma]\}\cup X_{\bar\gamma})$.
\end{enumerate}
Since each $z\in Z$ has exactly one (R3)-neighbour on each spoke $l_\tau$, $\tau\in T$, two elements of $Z$ have as
many common (R3)-neighbours as positions in which their words agree.

\begin{theorem}\label{thm:q4}
$R^3_2(D(10,10))\ge 23$.
\end{theorem}

\begin{proof}
We verify the hypotheses of Theorem~\ref{thm:frame} for the polarity frame with $u_0=(1:1:1)$ and the graph $H_1$
above. The rules (R1)--(R4) give pairs of different kinds, and distinct $(z,\tau)$ in (R3) give distinct pairs;
so $|E(H_1)|=3+9+27+4=43$.

\emph{Edge-disjointness}, by Lemma~\ref{lem:aff4}: poles are pairwise non-adjacent in $ER_4$; in (R2) the points of
$l_{\sigma(\tau)}$ are not in $\F_4\tau$; in (R3) the neighbours of $O$ in $ER_4$ are poles, the (R3)-neighbours of
$P[\gamma],P[\bar\gamma]$ lie on spokes $l_\tau$ with $\tau\in T$, and for affine $z\ne O$ the last row of Table~\ref{tab:words}
shows $\det(z,\cdot)\ne1$ on its three (R3)-neighbours; in (R4) $X_\gamma\subset l_{\bar\gamma}$ and $X_{\bar\gamma}\subset l_\gamma$.

\emph{Condition (i).} A point $f\in l_\tau$ of $S$ ($\tau\in T$) lies on exactly one edge of type (R2), from
$P[\sigma^{-1}(\tau)]$, and on three edges of type (R3) by (W2); so $\deg_{H_1}(f)=4$. Points of $X_\gamma\cup X_{\bar\gamma}$
have degree $3+1$, the points $O,(\ob,1),(\omega,1)$ have degree $3$, the poles $P[\tau]$ ($\tau\in T$) have degree $2+3$,
and $P[\gamma],P[\bar\gamma]$ have degree $3+2$, as required.

\emph{Condition (iv).} We show that each pole reaches each of the other $20$ points.

(a) A pole $P[\tau]$, $\tau\in T$, with $T=\{\tau,\tau',\tau''\}$. Its neighbourhood is $\{P[\tau'],P[\tau'']\}\cup l_{\sigma(\tau)}$. The
points of $l_{\sigma(\tau')}$ and $l_{\sigma(\tau'')}$ are adjacent to $P[\tau']$ and $P[\tau'']$, so $P[\tau]$ reaches all of
$S$. Every $z\in Z$ has an (R3)-neighbour on $l_{\sigma(\tau)}$, so $P[\tau]$ reaches all of $Z$.

(b) The pole $P[\gamma]$. Its neighbourhood is $F_\gamma\cup X_\gamma$, where $F_\gamma=\{(1,0),(0,\omega),(\omega,\omega)\}$ is given
by the word $011$. The poles $P[(1,1)]$, $P[(1,0)]$, $P[(0,1)]$ are adjacent by (R2) to $(1,0)$, $(0,\omega)$,
$(\omega,\omega)$ respectively. By (W1) and (W3) each of the six elements of $Z\setminus(\{P[\gamma]\}\cup X_\gamma)$ agrees
with $011$ in exactly one position, and hence has an (R3)-neighbour in $F_\gamma$. The six points of $S\setminus F_\gamma$
are the (R3)-neighbours of the two points of $X_\gamma$, since by (W3) the words of $P[\gamma]$ and $X_\gamma$ are pairwise
different in every position. With $F_\gamma\cup X_\gamma$ this gives all $20$ points.

(c) The pole $P[\bar\gamma]$: the same argument with $F_{\bar\gamma}=\{(1,0),(0,\ob),(\ob,\ob)\}$ (word $022$) and
$X_{\bar\gamma}$; here $(1,0)$, $(0,\ob)$, $(\ob,\ob)$ are adjacent to $P[(1,1)]$, $P[(1,0)]$, $P[(0,1)]$.

Theorem~\ref{thm:frame} now gives a bad colouring of $K_{22}$.
\end{proof}

\section{The plane of order $5$}\label{sec:q5}

\begin{theorem}\label{thm:q5}
$R^3_2(D(15,15))\ge 33$.
\end{theorem}

\begin{proof}
Let $q=5$, so $a=15$, and use the polarity frame with $u_0=(0:0:1)$. In $\F_5$ we have $-1=4=2^2$, and every
affine point has coordinates in $\{0,\pm1,\pm2\}$. Put $e_1=(1,0)$, $e_2=(0,1)$ and $\nu(p)=p\circ p$. By
\eqref{eq:affER}, an affine point $p$ is absolute iff $\nu(p)=4$, and a pole $\infty_d$ iff $\nu(d)=0$. By
\eqref{eq:budget} the $H_1$-degree may be $9$ at absolute points and $8$ elsewhere. We split the points into classes.

Besides $O$ (with $\nu=0$) these are
$\Sigma_1=\{\pm e_1,\pm e_2\}$ ($\nu=1$), $\Sigma_4=\{\pm2e_1,\pm2e_2\}$ ($\nu=4$, absolute), $\Sigma_2=\{(\pm1,\pm1)\}$ ($\nu=2$),
$\Sigma_3=\{(\pm2,\pm2)\}$ ($\nu=3$) and $I=\{(\pm1,\pm2),(\pm2,\pm1)\}$ ($\nu=0$); the poles are
$\Pi_1=\{\infty_{e_1},\infty_{e_2}\}$, $\Pi_2=\{\infty_{(1,1)},\infty_{(1,-1)}\}$ and
$\Pi_0=\{\infty_{(1,2)},\infty_{(1,-2)}\}$ (absolute). A point $z\in I$ has one coordinate $\pm1$, in position $i(z)$, and one coordinate
$\pm2$, in position $j(z)$. $H_1$ has these $84$ edges:
\begin{enumerate}
\item[(P1)] $\infty_d$ -- $\lambda d$ for $d\in\{e_1,e_2,(1,1),(1,-1)\}$ and $\lambda\in\{\pm1,\pm2\}$.
\item[(P2)] $\Pi_1$ -- $\Sigma_2$; \quad $\Pi_2$ -- $\Sigma_4$; \quad $\Pi_0$ -- $\Sigma_1\cup \Sigma_2$ (all pairs).
\item[(A1)] $O$ -- $\Sigma_2$.
\item[(A2)] $y$ -- $z$ for $y\in \Sigma_1$, $z\in \Sigma_4$ on different axes, i.e.\ $\pm e_1$ -- $\pm 2e_2$ and $\pm e_2$ -- $\pm2e_1$.
\item[(A3)] $z$ -- $z_ie_i$ for $z\in I$, $i=i(z)$ (a point of $\Sigma_1$).
\item[(A4)] $z$ -- $(-z_j)e_j$ for $z\in I$, $j=j(z)$ (a point of $\Sigma_4$).
\item[(A5)] $y$ -- $z$ for $y\in \Sigma_2$, $z\in \Sigma_3$ with $y\circ z=0$, i.e.\ $\pm(1,s)$ -- $\pm(2,-2s)$ for $s=\pm1$.
\end{enumerate}

\emph{Edge-disjointness.} By \eqref{eq:affER} an affine pair is in $ER_5$ iff $y\circ z=4$. In (A1), (A2), (A5)
$y\circ z=0$; in (A3) $z\circ z_ie_i=z_i^2=1$; in (A4) $z\circ(-z_je_j)=-z_j^2=1$. A pair $\infty_d$, $p$ is in $ER_5$
iff $d\circ p=0$. In (P1) $d\circ\lambda d=\lambda\nu(d)\ne0$. In (P2): $e_k\circ(\pm1,\pm1)=\pm1$;
$(1,\pm1)\circ(\pm2,0)$ and $(1,\pm1)\circ(0,\pm2)$ are $\pm2$; $(1,\pm2)\circ(\pm1,0)=\pm1$,
$(1,\pm2)\circ(0,\pm1)=\pm2$, and $(1,\pm2)\circ(s,s')=s\pm2s'\in\{\pm1,\pm3\}$ for $s,s'=\pm1$.

\emph{Condition (i).} Counting the edges at each point gives the $H_1$-degrees: $O$: $4$; a point $\pm e_i$
of $\Sigma_1$: $1+2+2+2=7$ (P1, P2, A2, A3); $\Sigma_2$: $1+2+2+1+2=8$ (P1, P2 from $\Pi_1$ and $\Pi_0$, A1, A5); $\Sigma_3$:
$1+2=3$; $\Sigma_4$: $1+2+2+2=7$ (P1, P2, A2, A4); $I$: $2$; poles: $8$. All are within the budget.

\emph{Condition (iv).} We list, for each pole, how it reaches every
other point; by (A1), $O$ is adjacent to all of $\Sigma_2$, and by (A5) every point of $\Sigma_3$ has two neighbours in
$\Sigma_2$.

\noindent$\infty_{e_i}$ ($j$ the other index): $N_{H_1}(\infty_{e_i})=\{\pm e_i,\pm2e_i\}\cup \Sigma_2$. It reaches $O$ and $\Sigma_3$ through
$\Sigma_2$; $\pm e_j$ through $2e_i$ and $\pm2e_j$ through $e_i$ (A2). A point $z\in I$ has its (A3)- and
(A4)-neighbours on the axes $i(z)$ and $j(z)$, one of which is axis $i$, and all points of $\Sigma_1\cup \Sigma_4$ on axis $i$
lie in $N_{H_1}(\infty_{e_i})$.

\noindent$\infty_{(1,s)}$, $s=\pm1$: $N_{H_1}(\infty_{(1,s)})=\{\pm(1,s),\pm(2,2s)\}\cup \Sigma_4$. It reaches $O$ through $(1,s)$; $\Sigma_1$ and
$I$ through $\Sigma_4$ (A2, A4); $\pm(1,-s)$ through $(2,2s)$ and $\pm(2,-2s)$ through $(1,s)$ (A5).

\noindent$\infty_{(1,\pm2)}$: $N_{H_1}(\infty_{(1,\pm2)})=\Sigma_1\cup \Sigma_2$. It reaches $O$, $\Sigma_3$ through $\Sigma_2$, and $\Sigma_4$, $I$ through $\Sigma_1$.

\noindent Pairs of poles: two poles of $\Pi_1$, or one of $\Pi_1$ and one of $\Pi_0$, or two of $\Pi_0$, have
common neighbours in $\Sigma_2$; the two poles of $\Pi_2$ in $\Sigma_4$; $\infty_{(1,s)}$ and a pole of $\Pi_0$ have the common
neighbour $(1,s)$; $\infty_{e_i}$ and $\infty_{(1,s)}$ have $2e_i$.

So (i) and (iv) hold, and Theorem~\ref{thm:frame} gives a bad colouring of $K_{32}$.
\end{proof}

\section{All $a\ge 28$}\label{sec:all}

\begin{theorem}\label{thm:all}
For every integer $a\ge 28$, $R^3_2(D(a,a))\ge 2a+3$.
\end{theorem}

Throughout this section $q=7$, $u_0=(0:0:1)$, and $P,X_2,Q,\pi,C_w$ are as in Section~\ref{sec:polarity}; thus
$|P|=57$, $|X_2|=8$, $|Q|=48$ and $|C_w|=6$. Let $a\ge 28$ and $m=2a-56$; thus $m\ge0$ is even
and $a-1=27+m/2$.

\emph{Vertices and $H_2$.} Let $W=P\sqcup Y$ with $Y=\{r_0,\dots,r_{m-1}\}$, so $|W|=2a+1$. Let $X_2$ be the set
of poles and $X_1=W\setminus X_2=Q\cup\{u_0\}\cup Y$, so $|X_1|=49+m\ge a+1$. To each $r_j$ we assign a line
$L_j$ of $PG(2,7)$. In \emph{Regime I} ($m\le 34$) let $L_j=w_{j\bmod 8}^\perp$, where $w_0,\dots,w_7$ are
the poles, so the $L_j$ are lines through $u_0$. In \emph{Regime II} ($m\ge 36$) let $L_j=\ell_{j\bmod 57}$, where
$\ell_0,\dots,\ell_{56}$ are all the lines.
Let $H_2=ER_7\cup\{r_jp:\ p\in L_j\}$. So $N_{H_2}(r_j)=L_j$, and $Y$ is independent in $H_2$. For
$p\in P$ let $\mu(p)=|\{j:p\in L_j\}|$.

\begin{lemma}\label{lem:loads}
In Regime I, $\mu(u_0)=m$ and $\mu(p)\le\lceil m/8\rceil$ for $p\ne u_0$. In Regime II, write $m=57h+\rho$ with
$0\le\rho\le 56$; then $\mu(p)\le 8h+\min\{\rho,8\}$ for every $p$.
\end{lemma}

\begin{proof}
In Regime I each of the eight lines through $u_0$ is used at most $\lceil m/8\rceil$ times, and $p\ne u_0$ lies on
exactly one of them. In Regime II the lines $\ell_0,\dots,\ell_{\rho-1}$ are used $h+1$ times and the others $h$
times; a point lies on $8$ lines, at most $\min\{\rho,8\}$ of which are among the first $\rho$.
\end{proof}

\emph{Conditions (ii) and (iii).} Two points of $P$ are handled by Lemma~\ref{lem:ER}(b). Two new vertices
$r_i,r_j$ have the common $H_2$-neighbours $L_i\cap L_j\ne\emptyset$. A point $p\in L_j$ is adjacent to $r_j$. For $p\in P\setminus L_j$, the lines
$L_j$ and $p^\perp$ share a point $z$; then $z\ne p$, so $z$ is adjacent to $p$ in $ER_7$ and to $r_j$. This proves
(ii) for all pairs. For (iii), the points of $X_1\cap P$ are handled as in Section~\ref{sec:polarity}, and $r_j$
has the $H_2$-neighbours $L_j\cap u_0^\perp=L_j\cap X_2\ne\emptyset$.

\emph{Relays.} Choose $S\subseteq Q$ with $|S|=20$ and $|S\cap C_w|\in\{2,3\}$ for every pole $w$; for instance,
take three points from each of four classes and two from each of the other four (each class has six points). For $y\in X_1$
let $\Adm(y)=\{s\in S:\ s\ne y,\ sy\notin E(H_2)\}$.

\begin{lemma}\label{lem:adm}
For every $y\in X_1$, $|\Adm(y)|\ge 12$ and $|\Adm(y)\cap C_w|\le 3$ for every pole $w$.
\end{lemma}

\begin{proof}
The second claim is clear. We have $S\subseteq Q$, so $S\cap Y=\emptyset$. If $y\in Q$, then $N_{H_2}(y)\cap S=N_{ER_7}(y)\cap S$ has at
most $7$ elements by Lemma~\ref{lem:classes}(c), and $y$ itself may be a relay, so $|\Adm(y)|\ge 20-8$. If $y=u_0$,
then $N_{H_2}(u_0)\subseteq X_2\cup Y$ contains no relay. If $y=r_j$, then $N_{H_2}(r_j)\cap S\subseteq L_j\cap
Q$, which has at most $7$ elements: by Lemma~\ref{lem:classes}(b) if $u_0\notin L_j$, and because $L_j\cap Q$ is a
class otherwise.
\end{proof}

\begin{lemma}\label{lem:flow}
Let $\Lambda=\lceil(49+m)/6\rceil$. One can choose for every $y\in X_1$ two relays $s_y,s'_y\in\Adm(y)$ with
$\pi(s_y)\ne\pi(s'_y)$ such that every relay is chosen by at most $\Lambda$ vertices $y$.
\end{lemma}

\begin{proof}
Consider the network with a source, a sink, and the following arcs: source $\to y$ of capacity $2$ for each
$y\in X_1$; $y\to(y,w)$ of capacity $1$ for each pole $w$; $(y,w)\to s$ of capacity $1$ for each $s\in\Adm(y)\cap
C_w$; and $s\to$ sink of capacity $\Lambda$ for each $s\in S$. For every $y\in X_1$ and $s\in\Adm(y)$ send $2/|\Adm(y)|$
units along source $\to y\to(y,\pi(s))\to s\to$ sink. By Lemma~\ref{lem:adm}, an arc $(y,w)\to s$ carries
$2/|\Adm(y)|\le 1/6$, an arc $y\to(y,w)$ carries $2|\Adm(y)\cap C_w|/|\Adm(y)|\le 6/12$, and an arc $s\to$ sink
carries at most $2|X_1|/12=(49+m)/6\le\Lambda$. So this is a feasible flow; its value $2|X_1|$ equals the capacity
of the cut around the source, so it is a maximum flow. All capacities are integers, so by the integrity theorem of Ford and
Fulkerson~\cite{FF57,FF62} there is an integral flow of the same value. In it, each $y$ sends one unit to each of two
distinct nodes $(y,w)$, $(y,w')$, and each of these sends its unit to exactly one relay, in $\Adm(y)\cap C_w$ and
in $\Adm(y)\cap C_{w'}$ respectively. These two relays have different poles, and each relay receives at most
$\Lambda$ units.
\end{proof}

\begin{proof}[Proof of Theorem~\ref{thm:all}]
Let $H_1=E_1\cup E_2$ with $E_1$ as in Lemma~\ref{lem:relay} and $E_2=\{ys_y,\ ys'_y:\ y\in X_1\}$ from
Lemma~\ref{lem:flow}. Since $S$ meets all eight classes, Lemma~\ref{lem:relay} shows that $H_1$ and $H_2$ are
edge-disjoint and that (iv) holds. Conditions (ii), (iii) and $|X_1|\ge b+1$ were shown above, so by
Theorem~\ref{thm:frame} it remains to check (i).

Let $M$ bound $\mu(p)$ for $p\ne u_0$. Every point has $\deg_{ER_7}\le 8$ by Lemma~\ref{lem:ER}(a), with equality
for the poles and $u_0$, which are not absolute (for poles because $-1$ is not a square modulo $7$). A point $p$ has
$\deg_{H_2}(p)=\deg_{ER_7}(p)+\mu(p)$, and $\deg_{H_2}(r_j)=|L_j|=8$. Poles lie in no pair of $E_2$, and each
$y\in X_1$ lies in the two pairs $ys_y,ys'_y$ and in those pairs of $E_2$ in which it is the chosen relay.
Counting with multiplicity, $\deg_{H_1}+\deg_{H_2}$ is at most: for a pole, $8+M+(20-2)$ (as
$|S\cap C_w|\ge2$); for a relay $s$, $8+M+7+2+\Lambda$ (the seven poles other than $\pi(s)$, the two relays
chosen by $s$ itself, and at most $\Lambda$ vertices choosing $s$); for another point of $Q$, $8+M+2$; for $u_0$,
$8+\mu(u_0)+2$; for $r_j$, $8+2$. As $a-1=27+m/2$, (i) follows from (B1)~$M\le 1+m/2$, (B2)~$M+\Lambda\le 10+m/2$ and
(B3)~$\mu(u_0)\le 17+m/2$. Note that $\Lambda\le(54+m)/6$.

\emph{Regime I} ($0\le m\le 34$). By Lemma~\ref{lem:loads}, $M=\lceil m/8\rceil\le(m+7)/8$ and $\mu(u_0)=m$.
(B3) is equivalent to $m\le 34$ and is tight at $m=34$; this is why Regime~I stops there. (B1) holds as $(m+7)/8\le 1+m/2$. For (B2),
$\frac{m+7}{8}+\frac{m+54}{6}=\frac{7m+237}{24}\le\frac{12m+240}{24}$.

\emph{Regime II} ($m\ge 36$). By Lemma~\ref{lem:loads}, $\mu(p)\le M:=8h+\min\{\rho,8\}$ for all $p$, including
$u_0$, so (B3) follows from (B1). For (B2) it suffices that $M\le 1+m/3$. If $h=0$, then $M\le 8$ and $m\ge36$, so
$M\le 1+m/3\le 1+m/2$. If $h\ge1$, then $M\le 8h+8$ and $m\ge 57h$, and $M\le 8h+8\le 1+19h\le 1+m/3$.
\end{proof}

\section{Open problems}\label{sec:open}

\begin{problem}
Find the least $a$ with $R^3_2(D(a,a))>2a+2$; it satisfies $2\le a\le 10$, where $a\ge2$ follows from Theorem~\ref{thm:a1}. Decide whether
$R^3_2(D(a,a))=2a+2$ in the remaining balanced cases $2\le a\le 9$ and $a\in\{11,\dots,27\}\setminus\{15\}$. For $11\le a\le 27$ one might add vertices to the planes of order
$4$ or $5$ as in Section~\ref{sec:all}; the value $a=21=q(q+1)/2$ with $q=6$ is not available directly, since there
is no projective plane of order $6$ (Tarry~\cite{Ta}; Bruck and Ryser~\cite{BR}). For $a\le 9$, polarity frames on
$PG(2,q)$ alone do not suffice: they need $a\in\{3,6\}$; for $q=2$ condition (i) fails since non-absolute points
have $\deg_{ER_2}=3>a-1$, and with $q=3$ we get $\deg_{H_1}\le a-1-q=2$ everywhere, so a pole reaches at most
$2+2\cdot1<12$ points within distance two in $H_1$, contradicting (iv). Constructions with added vertices, as in
Section~\ref{sec:all}, are not ruled out for $a\le 9$.
\end{problem}

\begin{problem}
Determine $\lim_{a\to\infty}R^3_2(D(a,a))/a$, if it exists; it lies in $[2,3]$. Can colourings on more than
$2a+2$ vertices give $R^3_2(D(a,a))\ge(2+\delta)a$ for some $\delta>0$? Is the answer to Question~\ref{q:D} negative for $t\ge4$, or for
$t=3$ and those $D(a,b)$ for which the star bound $R^3_2(K_{1,b+1})$ is at least $a+b+2$ (by Lemma~\ref{lem:star}
this requires $b\ge 2a$)?
\end{problem}


{\footnotesize
\begin{thebibliography}{99}\setlength{\itemsep}{0pt}

\bibitem{ABCK} N.~Alon, M.~Buci\'c, M.~Christoph and M.~Krivelevich, The power of many colours, \emph{Forum Math.\ Sigma} \textbf{12} (2024), e118.



\bibitem{BDO} D.~Bal, L.~DeBiasio and E.~Oren-Dahan, On the multicolor Ramsey numbers of balanced double stars,
\emph{Discrete Math.} \textbf{349} (2026), no.~1, 114748.


\bibitem{BB} G.~Beam and M.~Budden, Weakened Gallai--Ramsey numbers, \emph{Surv.\ Math.\ Appl.} \textbf{13} (2018), 131--145.

\bibitem{Br} W.~G. Brown, On graphs that do not contain a Thomsen graph, \emph{Canad. Math. Bull.} \textbf{9}
(1966), 281--285.

\bibitem{BR} R.~H. Bruck and H.~J. Ryser, The nonexistence of certain finite projective planes, \emph{Canad. J.
Math.} \textbf{1} (1949), 88--93.

\bibitem{BK} M.~Buci\'c and A.~Khamseh, The $(t-1)$-chromatic Ramsey number for paths, \emph{J. Graph Theory}
\textbf{102} (2023), no.~4, 784--796.

\bibitem{Bu} M.~R. Budden, \emph{Weakened Ramsey Theory}, Discrete Mathematics and Its Applications, CRC Press
(Chapman \& Hall), Boca Raton, FL, 2026.

\bibitem{BuddenStar} M.~R. Budden, \emph{Star-Critical Ramsey Numbers for Graphs},
SpringerBriefs in Mathematics, Springer, Cham, 2023.


\bibitem{BMJ} M.~R. Budden, D.~Moun and M.~Jakhar, Star-critical weakened Ramsey numbers, \emph{Theory Appl.
Graphs} \textbf{12} (2025), no.~2, Art.~4.

\bibitem{BSZ} M.~Budden, M.~Stender and Y.~Zhang, Weakened Ramsey numbers and their hypergraph analogues, \emph{Integers} \textbf{17} (2017), 1--8.

\bibitem{BuIn} S.~A. Burr, Generalized Ramsey theory for graphs---a survey, in \emph{Graphs and Combinatorics}
(Proc. Capital Conf., George Washington Univ., 1973), Lecture Notes in Math. \textbf{406}, Springer, Berlin, 1974, 52--75.

\bibitem{BRo} S.~A. Burr and J.~A. Roberts, On Ramsey numbers for stars, \emph{Utilitas Math.} \textbf{4} (1973),
217--220.

\bibitem{CCL} K.~M. Chung, M.~L. Chung and C.~L. Liu, A generalization of Ramsey theory for graphs, with stars and
complete graphs as forbidden subgraphs, \emph{Congr. Numer.} \textbf{19} (1977), 155--161.

\bibitem{CL} K.~M. Chung and C.~L. Liu, A generalization of Ramsey theory for graphs, \emph{Discrete Math.}
\textbf{21} (1978), no.~2, 117--127.

\bibitem{ER} P.~Erd\H{o}s and A.~R\'enyi, On a problem in the theory of graphs, \emph{Magyar Tud. Akad. Mat.
Kutat\'o Int. K\"ozl.} \textbf{7} (1962), 623--641 (in Hungarian).

\bibitem{EHR} P.~Erd\H{o}s, A.~Hajnal and R.~Rado, Partition relations for cardinal numbers, \emph{Acta Math.\ Acad.\ Sci.\ Hungar.} \textbf{16} (1965), 93--196.


\bibitem{ERS} P.~Erd\H{o}s, A.~R\'enyi and V.~T. S\'os, On a problem of graph theory, \emph{Studia Sci. Math.
Hungar.} \textbf{1} (1966), 215--235.

\bibitem{FDS} F.~Flores Dub\'o and M.~Stein, On the Ramsey number of the double star, \emph{Discrete Math.}
\textbf{348} (2025), no.~1, 114227.

\bibitem{FF57} L.~R. Ford, Jr. and D.~R. Fulkerson, A simple algorithm for finding maximal network flows and an
application to the Hitchcock problem, \emph{Canad. J. Math.} \textbf{9} (1957), 210--218.

\bibitem{FF62} L.~R. Ford, Jr. and D.~R. Fulkerson, \emph{Flows in Networks}, Princeton University Press,
Princeton, NJ, 1962.

\bibitem{GHK} J.~W. Grossman, F.~Harary and M.~Klawe, Generalized Ramsey theory for graphs. X. Double stars,
\emph{Discrete Math.} \textbf{28} (1979), no.~3, 247--254.

\bibitem{GSS} A.~Gy\'arf\'as, G.~N. S\'ark\"ozy and S.~Selkow, Coverings by few monochromatic pieces: a
transition between two Ramsey problems, \emph{Graphs Combin.} \textbf{31} (2015), no.~1, 131--140.

\bibitem{Har} F.~Harary, Recent results on generalized Ramsey theory for graphs, in \emph{Graph Theory and
Applications} (Proc. Conf., Western Michigan Univ., 1972), Lecture Notes in Math. \textbf{303}, Springer, Berlin, 1972, 125--138.

\bibitem{HM} H.~Harborth and M.~M\"oller, Weakened Ramsey numbers, \emph{Discrete Appl. Math.} \textbf{95}
(1999), 279--284.

\bibitem{HLT} P.~E. Haxell, T.~{\L}uczak and P.~W. Tingley, Ramsey numbers for trees of small maximum degree,
\emph{Combinatorica} \textbf{22} (2002), no.~2, 287--320.

\bibitem{Khamseh2020} A.~Khamseh, A note on $(t-1)$-chromatic Ramsey number of linear forests,
\emph{Int. J. Comput. Math.: Comput. Syst. Theory} \textbf{5} (2020), no.~2, 92--97.

\bibitem{Khamseh2025} A.~Khamseh, A short note on the $(t-1)$-chromatic Ramsey number of linear forests,
\emph{Int. J. Comput. Math.: Comput. Syst. Theory} \textbf{10} (2025), no.~3, 117--125.

\bibitem{Kh18} A.~Khamseh, On $(t-1)$-coloured paths in $t$-coloured complete graphs, \emph{Bull.\ Belg.\ Math.\ Soc.\ Simon Stevin} \textbf{25}(2) (2018), 197--207.

\bibitem{KO} A.~Khamseh and G.~R. Omidi, A generalization of Ramsey theory for stars and one matching,
\emph{Math. Rep. (Bucur.)} \textbf{19(69)} (2017), no.~1, 85--92.

\bibitem{KO2} A.~Khamseh and G.~R. Omidi, A generalization of Ramsey theory for linear forests,
\emph{Int. J. Comput. Math.} \textbf{89} (2012), no.~10, 1303--1310.

\bibitem{NSZ} S.~Norin, Y.~R. Sun and Y.~Zhao, Asymptotics of Ramsey numbers of double stars, preprint (2016),
arXiv:1605.03612.

\bibitem{Pa} T.~D. Parsons, Graphs from projective planes, \emph{Aequationes Math.} \textbf{14} (1976), 167--189.

\bibitem{Ra} S.~P. Radziszowski, Small Ramsey numbers, \emph{Electron. J. Combin.}, Dynamic Survey DS1.

\bibitem{RS} J.~Ruotolo and Z.-X. Song, Multicolor Ramsey number for double stars, \emph{Discrete Math.}
\textbf{347} (2024), no.~7, 114034.

\bibitem{Ta} G.~Tarry, Le probl\`eme des 36 officiers, \emph{C. R. Assoc. Fran\c{c}. Av. Sci.} \textbf{29} (1900),
part~1, 122--123; part~2 (1901), 170--203.

\bibitem{YL} A.~Yi and Z.~Luo, The $s$-chromatic Ramsey number for stars, \emph{Discrete Math. Theor. Comput.
Sci.} \textbf{28} (2026), no.~3.

\end{thebibliography}
}
\end{document}